\ifdefined\XeTeXversion\else\pdfoutput=1\fi
\documentclass[11pt,reqno]{amsart}

\usepackage[T1]{fontenc}
\usepackage[utf8]{inputenc}
\usepackage{amsmath,amssymb,amsthm}
\usepackage[letterpaper,margin=0.75in]{geometry}
\usepackage[numbers,sort&compress]{natbib}
\usepackage[hidelinks]{hyperref}

\DeclareMathOperator{\vol}{vol}
\DeclareMathOperator{\conv}{conv}

\newcommand{\Sk}[1]{\mathcal{S}_{#1}}
\newcommand{\Om}[1]{\mathcal{O}_{#1}}

\newtheorem{theorem}{Theorem}[section]
\newtheorem{proposition}[theorem]{Proposition}
\newtheorem{lemma}[theorem]{Lemma}
\newtheorem{corollary}[theorem]{Corollary}
\theoremstyle{definition}
\newtheorem{definition}[theorem]{Definition}
\newtheorem{remark}[theorem]{Remark}
\newtheorem*{notation}{Notation}

\newcommand{\citedname}{}
\newtheorem*{citedstatement}{\citedname}
\newenvironment{cited}[2]
  {\renewcommand{\citedname}{#1}\begin{citedstatement}[#2]}
  {\end{citedstatement}}

\title[Inscribed polytopes of maximal volume of join type]
      {Inscribed polytopes of maximal volume\\ whose boundary is a join}
\author{Csaba Medgyes}
\address{Budapest, Hungary\newline
  ORCID: \href{https://orcid.org/0000-0002-2401-2140}{0000-0002-2401-2140}}
\email{csaba.medgyes.work@gmail.com}


\begin{document}

\begin{abstract}
  Let $Q$ be the convex hull of regular simplices and regular polygons with at
  most six vertices, inscribed in the unit spheres of mutually orthogonal
  subspaces that together span $\mathbb{R}^{d}$. We prove that $Q$ has the
  largest volume among all polytopes inscribed in the unit sphere and
  combinatorially equivalent to $Q$, and we give this volume in closed form.
  The boundary complex of $Q$ is a join of boundary complexes of simplices and
  polygons, and the proof removes these factors one at a time, using exterior
  algebra and, for the polygons, finite Fourier series.
\end{abstract}

\maketitle

\section{Introduction}
\label{sec:intro}

Which convex polytope with $n$ vertices, inscribed in the unit sphere
$\mathbb{S}^{d-1}$ of $\mathbb{R}^{d}$, has the largest volume? In three
dimensions the answer is known for $n \leq 10$ and for $n = 12$ and $32$, by
the work of Fejes T\'{o}th \cite[pp.~263--264]{fejes-toth-1964}, Berman and
Hanes \cite{berman-hanes-1970}, Wimmer \cite{wimmer-1998}, Hoehner and Ledford
\cite{hoehner-ledford-2026} and Hoehner \cite{hoehner-2026}. In higher
dimensions, Filliman stated that maximisers are simplicial, noting that the
argument of Berman and Hanes carries over
\cite[Theorem~8]{filliman-1990-exterior}, and Horv\'{a}th and L\'{a}ngi gave a
proof \cite[Lemma~1]{horvath-langi-2016}. For $n = d + 1$ the maximisers are
the regular simplices \cite[Corollary~1]{horvath-langi-2016}, and for
$n = d + 2$ they are the convex hulls of two regular simplices of dimensions
$\lfloor d/2\rfloor$ and $\lceil d/2\rceil$ in orthogonal subspaces
\cite[Theorem~2]{horvath-langi-2016}. For $n = d + 3$ and odd $d$ they are
the convex hulls of three regular simplices of dimensions $\lfloor d/3\rfloor$
or $\lceil d/3\rceil$ in mutually orthogonal subspaces
\cite[Theorem~3]{horvath-langi-2016}. In dimension four the cases $n = 7$ to
$10$ were settled in \cite{medgyes-maxvol-d4}, and in dimension five the case
$n = 9$ in \cite{medgyes-maxvol-d5}; Ye announced the latter result with a
different proof \cite{ye-d5-n9-2026}.

In dimension at least four, all these maximisers have the same form: they are
convex hulls of regular simplices and regular polygons, inscribed in the unit
spheres of mutually orthogonal subspaces. For example, the maximiser in
dimension four is the convex hull of a square and a regular pentagon for
$n = 9$, and of two regular pentagons for $n = 10$
\cite[Theorem~1.1]{medgyes-maxvol-d4}. The boundary complex of such a polytope
is the join of the boundary complexes of the simplices and polygons: each of
its facets is spanned by one facet of every simplex and one edge of every
polygon. This raises the question that we study here: does such a polytope
have the largest volume among all inscribed polytopes of its own combinatorial
type?

Our main interest is in the case of several polygons with five or six
vertices. For two polygons with at most five vertices each, in dimension four,
the answer is positive by \cite[Theorem~5.1]{medgyes-maxvol-d4}; we extend
this to any number of polygons with at most six vertices, together with any
number of simplices, in every dimension. If at most one polygon has more than
four vertices, the question is close to known results. Horv\'{a}th and
L\'{a}ngi answered it for the regular cross-polytope, the convex hull of $d$
mutually orthogonal diameters \cite[Corollary~3]{horvath-langi-2016}, and
\cite[Lemma~2]{horvath-langi-2016} gives the answer for all these types under
the assumption that the largest volume within the type is attained
(Remark~\ref{rem:lemma2}). For simplices of equal dimension it also follows
from a result of Filliman on the projections of a regular simplex
\cite[Section~3]{filliman-1990-extreme} (Remark~\ref{rem:filliman}). We prove
the following, without assuming that the largest volume is attained.

\begin{theorem}
  \label{thm:intro}
  Let $Q \subset \mathbb{R}^{d}$, $d \geq 2$, be the convex hull of regular
  simplices of dimensions $k_{1}, \ldots, k_{r} \geq 1$ and regular polygons
  with $m_{1}, \ldots, m_{s}$ vertices, $3 \leq m_{i} \leq 6$, inscribed in
  the unit spheres of mutually orthogonal linear subspaces that together span
  $\mathbb{R}^{d}$. Then every polytope $P$ inscribed in $\mathbb{S}^{d-1}$
  and combinatorially equivalent to $Q$ satisfies
  \[
    \vol_{d}(P) \leq \vol_{d}(Q)
      = \frac{1}{d!}
        \prod_{i=1}^{r}\frac{(k_{i}+1)^{(k_{i}+1)/2}}{k_{i}^{k_{i}/2}}
        \prod_{i=1}^{s} m_{i}\sin\frac{2\pi}{m_{i}}.
  \]
\end{theorem}

This is Theorem~\ref{thm:main}, stated there in terms of joins. It compares
$Q$ only with polytopes of its own type. To show that $Q$ has the largest
volume among all inscribed polytopes with the same number of vertices, one
also has to bound the volume of every other type. We do not prove that $Q$ is
the only maximiser of its type.

The difficulty is that in an arbitrary polytope $P$ of the type of $Q$, the
vertices belonging to different simplices and polygons need not lie in
orthogonal subspaces. We therefore remove the simplices and polygons one at a
time. The volume of $P$ is a sum of determinants, which we write as a pairing
of two exterior products, one from the vertices of the simplex or polygon to be
removed and one from all the other vertices. Projecting the other vertices
onto an orthogonal complement then bounds the volume by a product of two
factors, one for the removed part and one for the rest. For a simplex this is a
single step. For a polygon we first expand its vertices in the real discrete
Fourier basis, as in \cite{medgyes-maxvol-d4} and as Schoenberg did for plane
polygons \cite{schoenberg-1950}, and apply the step to each frequency; the
restriction $m_{i} \leq 6$ comes from this expansion (Remark~\ref{rem:sharp}).
Both reductions hold when the rest is an arbitrary complex, not only a join of
simplices and polygons (Corollary~\ref{cor:reduction}). After the background in
Section~\ref{sec:prelim}, Section~\ref{sec:joins} defines joins and computes
their signed volumes, Section~\ref{sec:reduction} proves the two reductions,
and Section~\ref{sec:product} proves the theorem and relates it to the earlier
results.

\section{Preliminaries}
\label{sec:prelim}

Statements quoted from other papers are printed under the name and number they
have there, and are quoted word for word. We cite \cite{medgyes-maxvol-d4}
often; although the main results there are in dimension four, the preliminary
statements quoted below hold in every dimension as stated.

\subsection{Inscribed polytopes and normalisation constants}

\begin{cited}{Notation}{{\cite[Section~1]{horvath-langi-2016}}}
  Throughout the paper, by a polytope we mean a convex polytope. The vertex set
  of a polytope $P$ is denoted by $V(P)$. We denote the family of
  $d$-dimensional polytopes, with $n$ vertices and inscribed in the unit sphere
  $\mathbb{S}^{d-1}$, by $\mathcal{P}_{d}(n)$. We denote $d$-dimensional
  volume by $\vol_{d}$, and set
  $v_{d}(n) = \max\{\vol_{d}(P) : P \in \mathcal{P}_{d}(n)\}$.
\end{cited}

\begin{cited}{Remark 2.1}{{\cite[Remark~2.1]{medgyes-maxvol-d4}}}
  For $n \geq d + 1$, $v_{d}(n)$ is attained by some
  $P \in \mathcal{P}_{d}(n)$. Indeed, the volume of
  $\conv\{p_{1}, \ldots, p_{n}\}$ is continuous on the compact set
  $(\mathbb{S}^{d-1})^{n}$, so it attains its maximum at some $p$, and this
  maximum is positive. Every point of $\mathbb{S}^{d-1}$ other than the
  $p_{i}$ lies outside their convex hull, so if two $p_{i}$ coincided,
  replacing one of them by such a point would strictly increase the volume.
  Hence the $p_{i}$ are distinct, they are the vertices of
  $\conv\{p_{1}, \ldots, p_{n}\} \in \mathcal{P}_{d}(n)$, and its volume is
  $v_{d}(n)$.
\end{cited}

\begin{cited}{Corollary 1}{{\cite[Corollary~1]{horvath-langi-2016}}}
  If $P \in \mathcal{P}_{d}(d + 1)$ and $\vol_{d}(P) = v_{d}(d + 1)$, then
  $P$ is a regular simplex inscribed in $\mathbb{S}^{d-1}$.
\end{cited}

\begin{remark}[{\cite[proof of Theorem~2]{horvath-langi-2016}}]
  \label{rem:regularsimplex}
  It is well-known (and can be easily computed from its standard
  representation in $\mathbb{R}^{k}$) that the volume of a regular
  $k$-dimensional simplex inscribed in $\mathbb{S}^{k-1}$ is
  $\frac{(k+1)^{\frac{k+1}{2}}}{k^{\frac{k}{2}}\, k!}$.
\end{remark}

\begin{notation}
  Throughout the paper we write
  \begin{equation}
    \label{eq:constants}
    c_{k} = (k+1)^{(k+1)/2}\,k^{-k/2} \quad (k \geq 1), \qquad
    \gamma_{m} = m\sin\frac{2\pi}{m} \quad (m \geq 3).
  \end{equation}
  By Remark~\ref{rem:regularsimplex}, $c_{k}$ is $k!$ times the volume of a
  regular $k$-simplex inscribed in $\mathbb{S}^{k-1}$ (for $k = 1$,
  $c_{1} = 2$, the length of a diameter). Since a regular $m$-gon inscribed in
  $\mathbb{S}^{1}$ has area $\frac{m}{2}\sin\frac{2\pi}{m}$
  \cite[Section~2.6]{medgyes-maxvol-d4}, $\gamma_{m}$ is $2!$ times its area.
\end{notation}

\subsection{Oriented complexes, signed complexes and signed volume}

For $v_{1}, \ldots, v_{a} \in \mathbb{R}^{a}$, $\det(v_{1}, \ldots, v_{a})$
denotes the determinant of the matrix with columns $v_{1}, \ldots, v_{a}$.
The volume of a simplicial polytope can be written as a sum of determinants
over its coherently oriented facets.

\begin{cited}{Definition 2.6}{{\cite[Definition~2.6]{medgyes-maxvol-d4}}}
  An \emph{orientation} of a finite set is an ordering of its elements up to
  even permutations. Let $\mathcal{C} = (n, \mathcal{F})$, where
  $\mathcal{F}$ is a finite set of ordered $d$-tuples
  $F = (F_{1}, \ldots, F_{d})$ of distinct elements of $\{1, \ldots, n\}$,
  called facets. Deleting $F_{a}$ gives a ridge, with the orientation of
  $(F_{1}, \ldots, \widehat{F_{a}}, \ldots, F_{d})$ if $a$ is even and the
  opposite one if $a$ is odd. The orientation of $\mathcal{C}$ is
  \emph{coherent} if every ridge lies in exactly two facets and these induce
  opposite orientations on it.
\end{cited}

\begin{cited}{Definition 2.7}{{\cite[Definition~2.7]{medgyes-maxvol-d4}}}
  A point $p = (p_{1}, \ldots, p_{n}) \in (\mathbb{R}^{d})^{n}$
  \emph{realises} $\mathcal{C}$ if $P = \conv\{p_{1}, \ldots, p_{n}\}$ has
  $n$ distinct vertices $p_{1}, \ldots, p_{n}$ and its facets are exactly the
  simplices $\conv p_{F}$, $F \in \mathcal{F}$. The \emph{signed volume} of
  $p$ is
  \begin{equation*}
    D(p) = \sum_{F \in \mathcal{F}} \det(p_{F_{1}}, \ldots, p_{F_{d}}).
  \end{equation*}
\end{cited}

Here $p_{F}$ is the set $\{p_{F_{1}}, \ldots, p_{F_{d}}\}$
\cite[Section~2.2]{medgyes-maxvol-d4}.

\begin{cited}{Lemma 2.8}{{\cite[Lemma~2.8]{medgyes-maxvol-d4}}}
  If the orientation of $\mathcal{C}$ is coherent and $p$ realises
  $\mathcal{C}$, then
  \[
    d!\,\vol_{d}(\conv\{p_{1}, \ldots, p_{n}\}) = |D(p)|.
  \]
\end{cited}

In Section~\ref{sec:joins} we combine boundary complexes of polytopes of
different dimensions $a$, including $1$-dimensional segments ($a = 1$). A
$1$-tuple has only one ordering, so an orientation of a $1$-element facet
cannot be recorded by a permutation; we therefore record an explicit sign
$\varepsilon_{F} = \pm 1$ on each facet.

\begin{definition}
  \label{def:type}
  Let $a \geq 1$. A \emph{signed complex} $\mathcal{C} = (n, \mathcal{F})$
  consists of a finite set $\mathcal{F}$ of ordered $a$-tuples
  $F = (F_{1}, \ldots, F_{a})$ of distinct elements of $\{1, \ldots, n\}$,
  called \emph{facets}, together with a sign $\varepsilon_{F} \in \{1, -1\}$
  for each $F \in \mathcal{F}$. Deleting $F_{s}$ gives a \emph{ridge}, whose
  orientation is that of $(F_{1}, \ldots, \widehat{F_{s}}, \ldots, F_{a})$
  multiplied by $(-1)^{s}\varepsilon_{F}$. The orientation of $\mathcal{C}$
  is \emph{coherent} if every ridge lies in exactly two facets and these
  induce opposite orientations on it. Realisations are defined as in
  Definition~2.7, and the \emph{signed volume} of
  $p \in (\mathbb{R}^{a})^{n}$ is
  \begin{equation}
    \label{eq:signed}
    D_{\mathcal{C}}(p) = \sum_{F \in \mathcal{F}}
      \varepsilon_{F}\det(p_{F_{1}}, \ldots, p_{F_{a}}).
  \end{equation}
\end{definition}

When every $\varepsilon_{F} = 1$, Definition~\ref{def:type} reduces to
Definitions~2.6 and~2.7 with $d = a$, since $(-1)^{s}$ is $1$ for even $s$
and $-1$ for odd $s$. For $a \geq 2$ the signs add no generality: any facet
with $\varepsilon_{F} = -1$ can be replaced by
$(F_{2}, F_{1}, F_{3}, \ldots, F_{a})$ with sign $1$, leaving its vertex set,
its induced ridge orientations and its term in $D_{\mathcal{C}}$ unchanged.
Lemma~2.8 therefore extends directly to signed complexes.

\begin{lemma}
  \label{lem:volume}
  Let $\mathcal{C}$ be a signed complex with $a$-tuples as facets,
  $a \geq 2$. If the orientation of $\mathcal{C}$ is coherent and $p$
  realises $\mathcal{C}$, then
  \[
    a!\,\vol_{a}(\conv\{p_{1}, \ldots, p_{n}\}) = |D_{\mathcal{C}}(p)|.
  \]
\end{lemma}

A combinatorial type of simplicial polytopes is determined by the vertex
sets of its facets \cite[Section~2.1]{medgyes-maxvol-d4}, so a polytope
$P \in \mathcal{P}_{a}(n)$ is combinatorially equivalent to a polytope with
boundary complex $\mathcal{C}$ if and only if its vertices can be labelled
$p_{1}, \ldots, p_{n}$ so that $p$ realises $\mathcal{C}$. Because our
reductions work on arbitrary point configurations on the sphere, without
assuming convexity, we maximise $|D_{\mathcal{C}}|$ over all of
$(\mathbb{S}^{a-1})^{n}$.

\begin{definition}
  \label{def:sigma}
  For a signed complex $\mathcal{C}$ with $a$-tuples as facets, let
  \begin{equation*}
    \sigma(\mathcal{C}) = \max\bigl\{|D_{\mathcal{C}}(p)| :
      p \in (\mathbb{S}^{a-1})^{n}\bigr\}.
  \end{equation*}
\end{definition}

The maximum exists because $D_{\mathcal{C}}$ is continuous and
$(\mathbb{S}^{a-1})^{n}$ is compact. By Lemma~\ref{lem:volume}, whenever
$a \geq 2$ and $\mathcal{C}$ is coherently oriented, every polytope in
$\mathcal{P}_{a}(n)$ combinatorially equivalent to a polytope with boundary
complex $\mathcal{C}$ has volume at most $\sigma(\mathcal{C})/a!$.

\subsection{Exterior algebra}

To separate the vertices of one factor of a join from the rest, we express
sums of determinants using the exterior algebra $\Lambda^{k}\mathbb{R}^{N}$.
Filliman used it to express the volume of the projections of a polytope, as
long as their combinatorial type does not change, as a linear function of a
decomposable $k$-vector \cite[Theorem~1]{filliman-1990-exterior}.

\begin{cited}{Definition 2.17}{{\cite[Definition~2.17]{medgyes-maxvol-d4}}}
  The space $\Lambda^{2}\mathbb{R}^{N}$ of \emph{bivectors} is the space of
  real skew-symmetric $N \times N$ matrices. The \emph{wedge product} of
  $v, w \in \mathbb{R}^{N}$ is the bivector
  $v \wedge w = vw^{\mathsf{T}} - wv^{\mathsf{T}}$.
\end{cited}

On $\Lambda^{2}\mathbb{R}^{N}$ the inner product is
$\langle X, Y\rangle = \frac12\operatorname{tr}(X^{\mathsf{T}}Y)
= \sum_{k<l} X_{kl}Y_{kl}$ \cite[Section~2.7]{medgyes-maxvol-d4}, so the
bivectors $e_{k} \wedge e_{l}$, $k < l$, form an orthonormal basis.

\begin{cited}{Lemma 2.19}{{Lagrange's identity
    \cite[Lemma~2.19]{medgyes-maxvol-d4}}}
  For $a, b \in \mathbb{R}^{N}$,
  $|a \wedge b|^{2} = |a|^{2}|b|^{2} - (a \cdot b)^{2}$.
\end{cited}

We use Lemma~2.19 in the form
\begin{equation}
  \label{eq:lagrange}
  |y \wedge z| \leq |y|\,|z| \leq \tfrac{1}{2}\bigl(|y|^{2} + |z|^{2}\bigr).
\end{equation}

For products of $k \geq 1$ vectors we use the space of $k$-vectors.

\begin{definition}
  \label{def:kvectors}
  Let $1 \leq k \leq N$, and let $e_{1}, \ldots, e_{N}$ be the standard
  orthonormal basis of $\mathbb{R}^{N}$. The space $\Lambda^{k}\mathbb{R}^{N}$
  of \emph{$k$-vectors} is the real inner-product space with orthonormal basis
  $e_{i_{1}} \wedge \dots \wedge e_{i_{k}}$, $1 \leq i_{1} < \dots < i_{k}
  \leq N$, and the \emph{wedge product} $v_{1} \wedge \dots \wedge v_{k}$ of
  $v_{1}, \ldots, v_{k} \in \mathbb{R}^{N}$ is the unique multilinear,
  alternating map extending these basis elements. A $k$-vector of the form
  $v_{1} \wedge \dots \wedge v_{k}$ is \emph{decomposable}. For a top-degree
  element $X \in \Lambda^{N}\mathbb{R}^{N}$, $[X] \in \mathbb{R}$ denotes its
  coefficient on $e_{1} \wedge \dots \wedge e_{N}$.
\end{definition}

For $k = 2$ this agrees with Definition~2.17 and its inner product. We
use two properties of $k$-vectors throughout. First, a decomposable $k$-vector
$\omega = v_{1} \wedge \dots \wedge v_{k}$ is nonzero if and only if
$v_{1}, \ldots, v_{k}$ are linearly independent; in that case its norm
$|\omega|$ is the square root of the Gram determinant
$\det(v_{i} \cdot v_{j})$, which equals
$k!\,\vol_{k}(\conv\{0, v_{1}, \ldots, v_{k}\})$. Second, for $k = N$ we have
$[v_{1} \wedge \dots \wedge v_{N}] = \det(v_{1}, \ldots, v_{N})$, and the
wedge product is associative, so
$[v_{1} \wedge \dots \wedge v_{a} \wedge w_{1} \wedge \dots \wedge w_{b}]
= \det(v_{1}, \ldots, v_{a}, w_{1}, \ldots, w_{b})$ whenever $a + b = N$.

\subsection{Polygons and finite Fourier series}

To bound a polygon factor we expand its vertices in the real discrete Fourier
basis, which turns its area bivector into a sum of decomposable bivectors, one
for each frequency.

\begin{cited}{Area vector}{{\cite[Section~3, (4)]{medgyes-maxvol-d4}}}
  For $m \geq 3$ and $x = (x_{1}, \ldots, x_{m}) \in (\mathbb{R}^{N})^{m}$,
  with indices modulo $m$, let
  \begin{equation*}
    \mathcal{A}(x) = \sum_{j=1}^{m} x_{j} \wedge x_{j+1}.
  \end{equation*}
\end{cited}

\begin{cited}{Notation}{{\cite[Section~4]{medgyes-maxvol-d4}}}
  Let $m \geq 3$ and $\theta = 2\pi/m$, and take indices modulo $m$. Let
  $\mathcal{B} \subset \mathbb{R}^{m}$ consist of the vectors $f_{k}$,
  $g_{k}$ for $1 \leq k < m/2$, with entries
  \[
    f_{k,j} = \sqrt{2/m}\,\cos(jk\theta), \qquad
    g_{k,j} = \sqrt{2/m}\,\sin(jk\theta),
  \]
  of $f_{0}$, with all entries $1/\sqrt{m}$, and, if $m$ is even, of
  $f_{m/2}$, with entries $(-1)^{j}/\sqrt{m}$. For $x = (x_{1}, \ldots,
  x_{m}) \in (\mathbb{R}^{N})^{m}$ let
  \[
    y_{k} = \sum_{j=1}^{m} f_{k,j}\, x_{j}, \qquad
    z_{k} = \sum_{j=1}^{m} g_{k,j}\, x_{j} \qquad \in \mathbb{R}^{N}
  \]
  for every $f_{k}$, respectively $g_{k}$, in $\mathcal{B}$.
\end{cited}

\begin{cited}{Lemma 4.1}{{\cite[Lemma~4.1]{medgyes-maxvol-d4}}}
  The set $\mathcal{B}$ is an orthonormal basis of $\mathbb{R}^{m}$. Hence,
  for every $x \in (\mathbb{R}^{N})^{m}$ and $j = 1, \ldots, m$,
  \begin{equation*}
    x_{j} = \tfrac{1}{\sqrt{m}}\, y_{0}
      + \sum_{1 \leq k < m/2} x^{(k)}_{j}
      \;\Bigl[ + \tfrac{(-1)^{j}}{\sqrt{m}}\, y_{m/2} \Bigr],
    \qquad
    x^{(k)}_{j} = \sqrt{2/m}\,\bigl(\cos(jk\theta)\, y_{k}
      + \sin(jk\theta)\, z_{k}\bigr),
  \end{equation*}
  and
  \begin{equation*}
    \sum_{j=1}^{m} |x_{j}|^{2} = |y_{0}|^{2}
      + \sum_{1 \leq k < m/2} \bigl(|y_{k}|^{2} + |z_{k}|^{2}\bigr)
      \;\bigl[ + |y_{m/2}|^{2} \bigr],
  \end{equation*}
  where the bracketed terms appear only if $m$ is even.
\end{cited}

\begin{cited}{Lemma 4.2}{{\cite[Lemma~4.2]{medgyes-maxvol-d4}}}
  For every $x \in (\mathbb{R}^{N})^{m}$,
  \begin{equation*}
    \mathcal{A}(x) = \sum_{1 \leq k < m/2} 2\sin(k\theta)\; y_{k} \wedge z_{k}.
  \end{equation*}
\end{cited}

We use Parseval's identity (the second formula of Lemma~4.1) and Lemma~4.2
through the following bound.

\begin{lemma}
  \label{lem:frequencies}
  Let $m \geq 3$, $\theta = 2\pi/m$, and $x \in (\mathbb{R}^{N})^{m}$ with
  $\sum_{j=1}^{m}|x_{j}|^{2} \leq m$. Then
  \begin{equation*}
    \sum_{1 \leq k < m/2} 2\sin(k\theta)\,|y_{k} \wedge z_{k}|
      \leq m\max_{1 \leq k < m/2}\sin(k\theta),
  \end{equation*}
  and for $3 \leq m \leq 6$ the right-hand side equals $\gamma_{m}$.
\end{lemma}

\begin{proof}
  Sums and maxima over $k$ run over $1 \leq k < m/2$. The weights
  $\sin(k\theta)$ are positive because $0 < k\theta < \pi$. By
  \eqref{eq:lagrange} and the second formula of Lemma~4.1,
  \begin{equation*}
    \sum_{k} 2\sin(k\theta)\,|y_{k} \wedge z_{k}|
      \leq \max_{k}\sin(k\theta)\sum_{k}\bigl(|y_{k}|^{2} + |z_{k}|^{2}\bigr)
      \leq \max_{k}\sin(k\theta)\sum_{j=1}^{m}|x_{j}|^{2}
      \leq m\max_{k}\sin(k\theta).
  \end{equation*}
  For $3 \leq m \leq 6$ the only frequencies are $k = 1$, together with
  $k = 2$ when $m \in \{5, 6\}$. Since $\sin\frac{4\pi}{5} < \sin\frac{2\pi}{5}$
  and $\sin\frac{4\pi}{6} = \sin\frac{2\pi}{6}$, the maximum is attained at
  $k = 1$, giving $m\sin\frac{2\pi}{m} = \gamma_{m}$.
\end{proof}

\section{Joins}
\label{sec:joins}

The polytopes of Theorem~\ref{thm:main} are direct sums of simplices and
polygons placed in mutually orthogonal subspaces. Each facet of such a direct
sum combines one facet from each summand, so its boundary complex is the
simplicial join of the boundary complexes of the summands. This section
defines the join of two signed complexes and the two families of factors,
verifies coherence, and establishes the determinant identities needed later.

\subsection{The join}

\begin{definition}
  \label{def:join}
  Let $\mathcal{C} = (n, \mathcal{F})$ be a signed complex with $a$-tuples
  as facets and $\mathcal{C}' = (n', \mathcal{F}')$ one with $b$-tuples. The
  \emph{join} $\mathcal{C} * \mathcal{C}'$ is the signed complex with
  $n + n'$ vertices whose facets are the $(a+b)$-tuples
  \begin{equation*}
    (F, F' + n) = (F_{1}, \ldots, F_{a},\ F'_{1} + n, \ldots, F'_{b} + n),
    \qquad F \in \mathcal{F},\ F' \in \mathcal{F}',
  \end{equation*}
  with signs $\varepsilon_{F}\varepsilon_{F'}$.
\end{definition}

Here $F' + n$ shifts every vertex index of $F'$ by $n$, so the two vertex
sets $\{1, \ldots, n\}$ and $\{n + 1, \ldots, n + n'\}$ are disjoint and
each facet of $\mathcal{C} * \mathcal{C}'$ is a facet of $\mathcal{C}$
followed by a facet of $\mathcal{C}'$. The join is associative. Exchanging
the two factors relabels the vertices and moves $b$ columns past $a$ columns
in every facet, multiplying $D_{\mathcal{C} * \mathcal{C}'}$ by $(-1)^{ab}$;
in particular, $\sigma(\mathcal{C} * \mathcal{C}')$ does not depend on the
order of the factors.

\subsection{Two families of factors}

\begin{definition}
  \label{def:simplexboundary}
  Let $k \geq 1$. The \emph{simplex boundary} $\Sk{k}$ has $k + 1$ vertices
  and the $k + 1$ facets
  \begin{equation*}
    F^{j} = (1, \ldots, \widehat{j}, \ldots, k+1)
    \quad\text{with sign } (-1)^{j-1}, \qquad j = 1, \ldots, k + 1.
  \end{equation*}
\end{definition}

The facets of $\Sk{k}$ are the facets of a $k$-simplex, with the standard
alternating boundary signs $(-1)^{j-1}$. For example, $\Sk{1}$ has the two
$1$-element facets $(2)$ and $(1)$ with signs $1$ and $-1$, so
$D_{\Sk{1}}(p) = p_{2} - p_{1}$ for $p \in (\mathbb{R}^{1})^{2}$; and
$\Sk{2}$ has the three edges $(2, 3)$, $(1, 3)$ and $(1, 2)$ of a triangle
with signs $1$, $-1$ and $1$.

\begin{definition}
  \label{def:cycle}
  Let $m \geq 3$. The \emph{cycle} $\Om{m}$ has $m$ vertices and the $m$
  facets $(j, j+1)$, $j = 1, \ldots, m$, with indices modulo $m$ and all
  signs $1$.
\end{definition}

The facets of $\Om{m}$ are the consecutive edges of an $m$-gon. For
$x \in (\mathbb{R}^{2})^{m}$, $D_{\Om{m}}(x)$ is the single coordinate of
$\mathcal{A}(x)$, twice the signed area of the polygon $x_{1} \cdots x_{m}$.
The type $\mathcal{J}_{m,l}$ of \cite[Definition~3.1]{medgyes-maxvol-d4} is
$\Om{m} * \Om{l}$.

\begin{remark}
  \label{rem:identifications}
  Up to relabelling, $\Om{3} = \Sk{2}$, since every edge of a triangle omits
  exactly one vertex, and $\Om{4} = \Sk{1} * \Sk{1}$, with the two diagonals
  of the square as the factors. The $d$-fold join
  $\Sk{1} * \dots * \Sk{1}$ is the boundary complex of the $d$-dimensional
  cross-polytope.
\end{remark}

\subsection{Coherence}

\begin{lemma}
  \label{lem:coherent}
  The orientations of $\Sk{k}$, $k \geq 1$, and of $\Om{m}$, $m \geq 3$, are
  coherent, and the join of two signed complexes with coherent orientations
  has a coherent orientation.
\end{lemma}

\begin{proof}
  Recall from Definition~\ref{def:type} that deleting entry $s$ of a facet
  $F$ induces the orientation of the remaining tuple multiplied by
  $(-1)^{s}\varepsilon_{F}$.

  \emph{Step 1: simplex boundaries.} A ridge of $\Sk{k}$ omits two vertices
  $i < j$, so it lies in exactly the two facets $F^{i}$ and $F^{j}$, and in
  both the remaining tuple is the increasing one. In $F^{i}$ the vertex $j$
  is at position $j - 1$, so the induced sign is
  $(-1)^{j-1}(-1)^{i-1}$; in $F^{j}$ the vertex $i$ is at position $i$, so
  the induced sign is $(-1)^{i}(-1)^{j-1}$. These are opposite.

  \emph{Step 2: cycles.} The ridge $(j)$ of $\Om{m}$ lies in exactly the two
  facets $(j-1, j)$ and $(j, j+1)$, which are distinct since $m \geq 3$.
  Deleting entry~$1$ of the first gives $-(j)$, and deleting entry~$2$ of
  the second gives $+(j)$.

  \emph{Step 3: joins.} Let $\mathcal{C} = (n, \mathcal{F})$ and
  $\mathcal{C}' = (n', \mathcal{F}')$ be coherently oriented, with $a$-tuples
  and $b$-tuples as facets. A ridge of $\mathcal{C} * \mathcal{C}'$ is
  obtained by deleting an entry from either the first block or the second.

  If an entry is deleted from the first block, the ridge is
  $(\rho, F' + n)$ for a ridge $\rho$ of $\mathcal{C}$ and a facet $F'$ of
  $\mathcal{C}'$, and it lies in exactly the facets $(G, F' + n)$ with
  $G \supset \rho$. Deleting entry $s \leq a$ of $(G, F' + n)$ multiplies
  $(\rho, F' + n)$ by $(-1)^{s}\varepsilon_{G}\varepsilon_{F'}$, which is
  the orientation that $G$ induces on $\rho$ followed by
  $\varepsilon_{F'}(F' + n)$. Since $\mathcal{C}$ is coherent, there are
  exactly two such facets $G$, and they induce opposite orientations on
  $\rho$, hence on the ridge.

  If an entry is deleted from the second block, the ridge is
  $(F, \rho' + n)$ for a facet $F$ of $\mathcal{C}$ and a ridge $\rho'$ of
  $\mathcal{C}'$. Deleting entry $a + s$ of $(F, G' + n)$ produces the
  sign $(-1)^{a+s}\varepsilon_{F}\varepsilon_{G'} =
  \bigl((-1)^{a}\varepsilon_{F}\bigr)\bigl((-1)^{s}\varepsilon_{G'}\bigr)$.
  The factor $(-1)^{a}\varepsilon_{F}$ is common to both facets $G' \supset
  \rho'$, while the two signs $(-1)^{s}\varepsilon_{G'}$ are opposite by the
  coherence of $\mathcal{C}'$.
\end{proof}

\subsection{Signed volumes of joins}

The alternating signs in $\Sk{k}$ allow us to collapse its facet sum into a
single determinant.

\begin{lemma}
  \label{lem:simplexsum}
  Let $p_{1}, \ldots, p_{k+1} \in \mathbb{R}^{d}$, and let $X$ stand for
  $d - k$ further columns in $\mathbb{R}^{d}$. Writing $p_{F^{j}}$ for the
  $k$ columns $p_{i}$, $i \in F^{j}$, in increasing order of $i$, we have
  \begin{equation*}
    \sum_{j=1}^{k+1}(-1)^{j-1}\det(p_{F^{j}}, X)
      = \det(p_{2} - p_{1}, \ldots, p_{k+1} - p_{1}, X).
  \end{equation*}
\end{lemma}

\begin{proof}
  Expand the right-hand side by multilinearity in its first $k$ columns.
  Any term in which $-p_{1}$ is chosen in two or more columns vanishes. The
  term with no $-p_{1}$ is $\det(p_{2}, \ldots, p_{k+1}, X) =
  \det(p_{F^{1}}, X)$. For $1 \leq i \leq k$, the term with $-p_{1}$ in
  column $i$ (replacing $p_{i+1}$) is
  \[
    -\det(p_{2}, \ldots, p_{i}, p_{1}, p_{i+2}, \ldots, p_{k+1}, X).
  \]
  Moving $p_{1}$ to the first column takes $i - 1$ transpositions, so this
  term equals $(-1)^{i}\det(p_{F^{i+1}}, X)$. Summing over all terms gives
  the left-hand side.
\end{proof}

When the two factors of a join are placed in orthogonal subspaces, the signed
volume factors into the product of the signed volumes of the two factors.

\begin{lemma}
  \label{lem:orthjoin}
  Let $\mathbb{R}^{d} = E \oplus E'$ be an orthogonal decomposition with
  $\dim E = a$, and let $u_{1}, \ldots, u_{d}$ be an orthonormal basis with
  $\det(u_{1}, \ldots, u_{d}) = 1$ such that $u_{1}, \ldots, u_{a}$ span $E$.
  Let $\mathcal{C}$ be a signed complex with $a$-tuples as facets and
  $\mathcal{C}'$ one with $(d-a)$-tuples. Let $p_{i} \in E$ and
  $q_{w} \in E'$, with coordinate vectors $\bar{p}_{i} \in \mathbb{R}^{a}$
  and $\bar{q}_{w} \in \mathbb{R}^{d-a}$ in the bases $u_{1}, \ldots, u_{a}$
  and $u_{a+1}, \ldots, u_{d}$. Then
  \begin{equation*}
    D_{\mathcal{C} * \mathcal{C}'}(p, q)
      = D_{\mathcal{C}}(\bar{p})\,D_{\mathcal{C}'}(\bar{q}).
  \end{equation*}
\end{lemma}

\begin{proof}
  Changing to the basis $u_{1}, \ldots, u_{d}$ is an orthogonal
  transformation of determinant $1$, so it preserves all determinants. In
  this basis, the matrix with columns $p_{F}$ and $q_{F'}$ is block diagonal
  with blocks $\bar{p}_{F}$ and $\bar{q}_{F'}$, so
  \begin{equation*}
    \det(p_{F}, q_{F'}) = \det(\bar{p}_{F})\,\det(\bar{q}_{F'}).
  \end{equation*}
  Multiplying by $\varepsilon_{F}\varepsilon_{F'}$ and summing over
  $F \in \mathcal{F}$ and $F' \in \mathcal{F}'$ gives
  $D_{\mathcal{C}}(\bar{p})\,D_{\mathcal{C}'}(\bar{q})$.
\end{proof}

\section{Removing one factor at a time}
\label{sec:reduction}

Lemma~\ref{lem:orthjoin} computes the signed volume of a join whose factors
lie in orthogonal subspaces. The vertices of an arbitrary inscribed polytope
need not be placed in this way. In this section we show that no other
placement gives a larger value than the product of the bounds for the single
factors. We do this by removing one factor at a time: for a join
$\mathcal{L} * \mathcal{C}'$, where $\mathcal{L}$ is $\Sk{k}$ or $\Om{m}$ and
$\mathcal{C}'$ is an arbitrary signed complex, we prove that
\begin{equation*}
  \sigma(\mathcal{L} * \mathcal{C}')
    \leq (\text{bound for } \mathcal{L})\cdot\sigma(\mathcal{C}').
\end{equation*}
Recall from Definition~\ref{def:sigma} that $\sigma(\mathcal{C}')$ is the
largest value of $|D_{\mathcal{C}'}|$ over all configurations of points on the
unit sphere, convex or not.

The proof has three steps: combine the vertices of the removed factor into
exterior products, project the remaining vertices orthogonally to them, and
move the projections back to the unit sphere. The last two steps do not depend
on the removed factor, and we treat them first.

\subsection{The remaining vertices}

We begin with the last step. The following lemma says that points in the unit
ball do not give a larger signed volume than points on the unit sphere.

\begin{lemma}
  \label{lem:ball}
  Let $\mathcal{C}$ be a signed complex with $n$ vertices and $b$-tuples as
  facets, and let $r = (r_{1}, \ldots, r_{n}) \in (\mathbb{R}^{b})^{n}$ with
  $|r_{w}| \leq 1$ for all $w$. Then
  $|D_{\mathcal{C}}(r)| \leq \sigma(\mathcal{C})$.
\end{lemma}

\begin{proof}
  Each vertex $w$ appears at most once in each facet, so when the other
  points are fixed, $D_{\mathcal{C}}(r)$ is an affine function of $r_{w}$,
  and $|D_{\mathcal{C}}(r)|$ is convex in $r_{w}$. Let $u = r_{w}/|r_{w}|$
  if $r_{w} \neq 0$, and let $u \in \mathbb{S}^{b-1}$ be any unit vector
  otherwise. Since $|r_{w}| \leq 1$, $r_{w}$ lies on the segment $[-u, u]$,
  so replacing $r_{w}$ by one of $\pm u$ does not decrease
  $|D_{\mathcal{C}}(r)|$. Doing this for $w = 1, \ldots, n$ in turn produces
  a configuration in $(\mathbb{S}^{b-1})^{n}$, where
  $|D_{\mathcal{C}}| \leq \sigma(\mathcal{C})$.
\end{proof}

The removed factor will contribute decomposable $a$-vectors
$\omega = v_{1} \wedge \dots \wedge v_{a}$. To collect the contribution of the
remaining vertices, let $\mathcal{C}' = (n', \mathcal{F}')$ be a signed
complex with $b$-tuples as facets, and for $q \in (\mathbb{R}^{d})^{n'}$ let
\begin{equation}
  \label{eq:psi}
  \Psi(q) = \sum_{F' \in \mathcal{F}'} \varepsilon_{F'}\,
    q_{F'_{1}} \wedge \dots \wedge q_{F'_{b}}
    \in \Lambda^{b}\mathbb{R}^{d}.
\end{equation}
If $a + b = d$, then
\begin{equation}
  \label{eq:pairing}
  [\omega \wedge \Psi(q)] = \sum_{F' \in \mathcal{F}'} \varepsilon_{F'}
    \det(v_{1}, \ldots, v_{a}, q_{F'_{1}}, \ldots, q_{F'_{b}}).
\end{equation}
The following lemma bounds this sum by a product in which one factor depends
only on $\omega$ and the other only on $\mathcal{C}'$. Both reductions rest on
it.

\begin{lemma}
  \label{lem:projection}
  Let $a, b \geq 1$ with $a + b = d$, let $\mathcal{C}'$ be a signed complex
  with $n'$ vertices and $b$-tuples as facets, and let
  $\omega \in \Lambda^{a}\mathbb{R}^{d}$ be decomposable. Then for all
  $q \in (\mathbb{S}^{d-1})^{n'}$,
  \begin{equation*}
    |[\omega \wedge \Psi(q)]| \leq |\omega|\,\sigma(\mathcal{C}').
  \end{equation*}
\end{lemma}

\begin{proof}
  If $\omega = 0$, both sides vanish. Otherwise let
  $\omega = v_{1} \wedge \dots \wedge v_{a}$, where $v_{1}, \ldots, v_{a}$
  span an $a$-dimensional subspace $E$.

  \emph{Step 1: an adapted basis.} Let $u_{1}, \ldots, u_{d}$ be an
  orthonormal basis of $\mathbb{R}^{d}$ with $\det(u_{1}, \ldots, u_{d}) = 1$
  such that $u_{1}, \ldots, u_{a}$ span $E$. Expanding each $v_{i}$ in
  $u_{1}, \ldots, u_{a}$ gives
  $\omega = \lambda\,u_{1} \wedge \dots \wedge u_{a}$ for some
  $\lambda \in \mathbb{R}$, and $|\lambda| = |\omega|$ since
  $|u_{1} \wedge \dots \wedge u_{a}| = 1$.

  \emph{Step 2: projection.} For each vertex $w$ of $\mathcal{C}'$, let
  $r_{w} = (u_{a+1} \cdot q_{w}, \ldots, u_{d} \cdot q_{w}) \in
  \mathbb{R}^{b}$ be the coordinate vector of the orthogonal projection of
  $q_{w}$ onto $E^{\perp}$. The component of $q_{w}$ in $E$ is a linear
  combination of $u_{1}, \ldots, u_{a}$, so it does not contribute to a
  determinant whose first columns are $u_{1}, \ldots, u_{a}$. Hence, for every
  facet $F'$ of $\mathcal{C}'$,
  \begin{equation*}
    \det(u_{1}, \ldots, u_{a}, q_{F'_{1}}, \ldots, q_{F'_{b}})
      = \det(r_{F'_{1}}, \ldots, r_{F'_{b}}),
  \end{equation*}
  since in the basis $u_{1}, \ldots, u_{d}$ the left-hand side is the
  determinant of a block diagonal matrix with blocks $I_{a}$ and
  $(r_{F'_{1}}, \ldots, r_{F'_{b}})$. Multiplying by
  $\lambda\,\varepsilon_{F'}$ and summing over the facets gives
  $[\omega \wedge \Psi(q)] = \lambda\,D_{\mathcal{C}'}(r)$.

  \emph{Step 3: back to the sphere.} Since $|r_{w}| \leq |q_{w}| = 1$ for
  every $w$, Lemma~\ref{lem:ball} gives
  $|D_{\mathcal{C}'}(r)| \leq \sigma(\mathcal{C}')$. Hence
  $|[\omega \wedge \Psi(q)]| = |\omega|\,|D_{\mathcal{C}'}(r)| \leq
  |\omega|\,\sigma(\mathcal{C}')$.
\end{proof}

It remains to write the signed volume of the join in the form
\eqref{eq:pairing} and to bound $|\omega|$. For a simplex this takes one
$k$-vector $\omega$, and for a polygon one bivector for each frequency.

\subsection{Removing a simplex}

The factor $\Sk{k}$ contributes the wedge product of the edge vectors
$p_{2} - p_{1}, \ldots, p_{k+1} - p_{1}$. Its norm is $k!$ times the
$k$-volume of the simplex, which we bound first.

\begin{lemma}
  \label{lem:simplex}
  Let $1 \leq k \leq d$ and $p_{1}, \ldots, p_{k+1} \in \mathbb{S}^{d-1}$.
  Then
  \begin{equation*}
    k!\,\vol_{k}(\conv\{p_{1}, \ldots, p_{k+1}\}) \leq c_{k}.
  \end{equation*}
\end{lemma}

\begin{proof}
  For $k = 1$ this says $|p_{2} - p_{1}| \leq 2 = c_{1}$. Let $k \geq 2$. We
  may assume that $p_{1}, \ldots, p_{k+1}$ are affinely independent, since
  otherwise the left-hand side is $0$.

  \emph{Step 1: the centre.} Let $z$ be the point of the affine hull of
  $p_{1}, \ldots, p_{k+1}$ nearest to the origin. Then $z$ is orthogonal to
  every $p_{i} - z$, so $|p_{i} - z|^{2} = |p_{i}|^{2} - |z|^{2} =
  1 - |z|^{2}$ for all $i$. Thus the $p_{i}$ lie on a sphere of radius
  $\rho = (1 - |z|^{2})^{1/2} \leq 1$ centred at $z$; since the $p_{i}$ are
  distinct, $\rho > 0$.

  \emph{Step 2: rescaling.} Translating by $-z$ and scaling by
  $1/\rho \geq 1$ maps the simplex into the $k$-dimensional linear subspace
  parallel to its affine hull, with all vertices on the unit sphere of that
  subspace, and multiplies its $k$-volume by $\rho^{-k} \geq 1$.

  \emph{Step 3: the regular simplex.} By Remark~2.1 of
  \cite{medgyes-maxvol-d4} and Corollary~1 of \cite{horvath-langi-2016}, the
  largest volume of a $k$-simplex inscribed in the unit sphere of a
  $k$-dimensional space is that of the regular one, which is $c_{k}/k!$.
\end{proof}

\begin{theorem}[Simplex reduction]
  \label{thm:simplexred}
  Let $1 \leq k < d$, and let $\mathcal{C}'$ be a signed complex with $n'$
  vertices and $(d-k)$-tuples as facets. For all
  $p \in (\mathbb{S}^{d-1})^{k+1}$ and $q \in (\mathbb{S}^{d-1})^{n'}$,
  \begin{equation*}
    |D_{\Sk{k} * \mathcal{C}'}(p, q)|
      \leq k!\,\vol_{k}(\conv\{p_{1}, \ldots, p_{k+1}\})\,
      \sigma(\mathcal{C}').
  \end{equation*}
  Hence $\sigma(\Sk{k} * \mathcal{C}') \leq c_{k}\,\sigma(\mathcal{C}')$.
\end{theorem}

For points in orthogonal subspaces and $\mathcal{C}' = \Sk{d-k}$, this bound
appears in the proof of \cite[Theorem~2]{horvath-langi-2016}.

\begin{proof}
  \emph{Step 1: combining the vertices of the simplex.} Each facet of
  $\Sk{k} * \mathcal{C}'$ is a facet $F^{j}$ of $\Sk{k}$ followed by a facet
  $F'$ of $\mathcal{C}'$, with sign $(-1)^{j-1}\varepsilon_{F'}$. For fixed
  $F'$, Lemma~\ref{lem:simplexsum} with $X = q_{F'}$ turns the sum over $j$
  into one determinant. By \eqref{eq:pairing},
  \begin{equation*}
    D_{\Sk{k} * \mathcal{C}'}(p, q)
      = \sum_{F' \in \mathcal{F}'}\varepsilon_{F'}
        \det(p_{2} - p_{1}, \ldots, p_{k+1} - p_{1}, q_{F'})
      = [\omega \wedge \Psi(q)],
  \end{equation*}
  where $\omega = (p_{2} - p_{1}) \wedge \dots \wedge (p_{k+1} - p_{1})$.

  \emph{Step 2: the bound.} The $k$-vector $\omega$ is decomposable, and
  $|\omega| = k!\,\vol_{k}(\conv\{p_{1}, \ldots, p_{k+1}\})$ by the Gram
  determinant. So Lemma~\ref{lem:projection} with $a = k$ gives the first
  inequality. By Lemma~\ref{lem:simplex}, $|\omega| \leq c_{k}$, and taking
  the maximum over $(p, q)$ gives the second.
\end{proof}

\subsection{Removing a polygon}

For $\Om{m}$ the vertices $x_{1}, \ldots, x_{m}$ of the removed factor enter
the signed volume through the area vector
$\mathcal{A}(x) = \sum_{j} x_{j} \wedge x_{j+1}$ of Section~\ref{sec:prelim}.
For $d \geq 4$ this bivector is in general not decomposable, so
Lemma~\ref{lem:projection} does not apply to it directly. The finite Fourier
series writes it as a sum of decomposable bivectors, one for each frequency,
and we apply the lemma to each of them.

\begin{theorem}[Cycle reduction]
  \label{thm:cyclered}
  Let $m \geq 3$ and $d \geq 3$, and let $\mathcal{C}'$ be a signed complex
  with $n'$ vertices and $(d-2)$-tuples as facets. For all
  $x \in (\mathbb{R}^{d})^{m}$ with $\sum_{j=1}^{m}|x_{j}|^{2} \leq m$ and all
  $q \in (\mathbb{S}^{d-1})^{n'}$,
  \begin{equation*}
    |D_{\Om{m} * \mathcal{C}'}(x, q)|
      \leq m \max_{1 \leq k < m/2}\sin\frac{2\pi k}{m}\cdot
      \sigma(\mathcal{C}').
  \end{equation*}
  Hence $\sigma(\Om{m} * \mathcal{C}') \leq \gamma_{m}\,\sigma(\mathcal{C}')$
  for $3 \leq m \leq 6$.
\end{theorem}

For $d = 4$, $\mathcal{C}' = \Om{l}$ and $m, l \leq 5$ this is the bound of
\cite[Theorem~5.1]{medgyes-maxvol-d4}, proved there via the Hodge star on
$\Lambda^{2}\mathbb{R}^{4}$ \cite[Lemma~3.4]{medgyes-maxvol-d4}.

\begin{proof}
  Let $\theta = 2\pi/m$, and let $y_{k}, z_{k} \in \mathbb{R}^{d}$ be the
  Fourier coefficients of $x$ from Section~\ref{sec:prelim}. All sums and
  maxima over $k$ run over $1 \leq k < m/2$.

  \emph{Step 1: combining the vertices of the polygon.} Each facet of
  $\Om{m} * \mathcal{C}'$ is an edge $(j, j+1)$ followed by a facet $F'$ of
  $\mathcal{C}'$, with sign $\varepsilon_{F'}$. By \eqref{eq:pairing} and
  Lemma~4.2 of \cite{medgyes-maxvol-d4},
  \begin{equation*}
    D_{\Om{m} * \mathcal{C}'}(x, q)
      = \sum_{j=1}^{m}\,[x_{j} \wedge x_{j+1} \wedge \Psi(q)]
      = [\mathcal{A}(x) \wedge \Psi(q)]
      = \sum_{k} 2\sin(k\theta)\,[y_{k} \wedge z_{k} \wedge \Psi(q)].
  \end{equation*}

  \emph{Step 2: the bound.} Each $y_{k} \wedge z_{k}$ is decomposable, and the
  weights $\sin(k\theta)$ are positive. So the triangle inequality,
  Lemma~\ref{lem:projection} with $a = 2$, and Lemma~\ref{lem:frequencies}
  give
  \begin{equation*}
    |D_{\Om{m} * \mathcal{C}'}(x, q)|
      \leq \sigma(\mathcal{C}')\sum_{k} 2\sin(k\theta)\,|y_{k} \wedge z_{k}|
      \leq \sigma(\mathcal{C}')\cdot m \max_{k}\sin(k\theta).
  \end{equation*}

  \emph{Step 3: points on the sphere.} Every $x \in (\mathbb{S}^{d-1})^{m}$
  satisfies $\sum_{j=1}^{m}|x_{j}|^{2} = m$, and
  $m\max_{k}\sin(k\theta) = \gamma_{m}$ for $3 \leq m \leq 6$ by
  Lemma~\ref{lem:frequencies}. This proves the last statement.
\end{proof}

\subsection{Removing several factors}

Since $\mathcal{C}'$ is arbitrary in both reductions, they can be applied
repeatedly.

\begin{corollary}
  \label{cor:reduction}
  Let
  \begin{equation*}
    \mathcal{C} = \Sk{k_{1}} * \dots * \Sk{k_{r}} * \Om{m_{1}} * \dots *
      \Om{m_{s}} * \mathcal{L}
  \end{equation*}
  with $k_{i} \geq 1$ and $3 \leq m_{i} \leq 6$, where $\mathcal{L}$ is a
  signed complex with $b$-tuples as facets, $b \geq 1$. Then
  \begin{equation*}
    \sigma(\mathcal{C}) \leq \sigma(\mathcal{L})
      \prod_{i=1}^{r} c_{k_{i}}\prod_{i=1}^{s}\gamma_{m_{i}}.
  \end{equation*}
\end{corollary}

\begin{proof}
  Apply Theorem~\ref{thm:simplexred} $r$ times and then
  Theorem~\ref{thm:cyclered} $s$ times. Since $\mathcal{L}$ is never removed,
  the complex that remains after each step has facets with at least
  $b \geq 1$ entries, so the hypotheses $k < d$ and $d \geq 3$ of the two
  theorems are satisfied at every step.
\end{proof}

\section{The main theorem}
\label{sec:product}

We first state the theorem. The upper bound
follows from Section~\ref{sec:reduction} once $\sigma$ is known for a
single factor, and equality is shown by placing regular simplices and polygons
in orthogonal subspaces.

\subsection{Statement}

\begin{theorem}
  \label{thm:main}
  Let $r, s \geq 0$, let $k_{1}, \ldots, k_{r} \geq 1$ and
  $3 \leq m_{1}, \ldots, m_{s} \leq 6$, and suppose that
  $d = k_{1} + \dots + k_{r} + 2s \geq 2$. Let
  \[
    \mathcal{C} = \Sk{k_{1}} * \dots * \Sk{k_{r}} * \Om{m_{1}} * \dots *
      \Om{m_{s}},
  \]
  and let $n = \sum_{i=1}^{r}(k_{i} + 1) + \sum_{i=1}^{s} m_{i}$ be its
  number of vertices. Then every polytope $P \in \mathcal{P}_{d}(n)$
  combinatorially equivalent to a polytope with boundary complex
  $\mathcal{C}$ satisfies
  \[
    \vol_{d}(P) \leq \frac{1}{d!}\prod_{i=1}^{r}c_{k_{i}}
      \prod_{i=1}^{s}\gamma_{m_{i}}.
  \]
  Equality holds for the convex hull of regular simplices of dimensions
  $k_{1}, \ldots, k_{r}$ and regular polygons with $m_{1}, \ldots, m_{s}$
  vertices, inscribed in the unit spheres of mutually orthogonal linear
  subspaces of $\mathbb{R}^{d}$.
\end{theorem}

\subsection{A single factor}

The following proposition says that for one simplex or one polygon the regular
one is optimal, even among configurations that are not convex.

\begin{proposition}
  \label{prop:factors}
  For every $k \geq 1$ and every $3 \leq m \leq 6$,
  \begin{equation*}
    \sigma(\Sk{k}) = c_{k} \qquad\text{and}\qquad \sigma(\Om{m}) = \gamma_{m}.
  \end{equation*}
  The maxima are attained by the vertices of a regular $k$-simplex inscribed
  in $\mathbb{S}^{k-1}$ and the consecutive vertices of a regular $m$-gon
  inscribed in $\mathbb{S}^{1}$. Each of these polytopes is simplicial,
  realises $\Sk{k}$ (respectively $\Om{m}$), and has the origin in its
  interior.
\end{proposition}

\begin{proof}
  \emph{Step 1: simplices.} By Lemma~\ref{lem:simplexsum} with no extra columns,
  $D_{\Sk{k}}(p) = \det(p_{2} - p_{1}, \ldots, p_{k+1} - p_{1})$, whose
  absolute value is $k!\,\vol_{k}(\conv\{p_{1}, \ldots, p_{k+1}\})$. By
  Lemma~\ref{lem:simplex} with $d = k$, this is at most $c_{k}$, with
  equality for a regular $k$-simplex inscribed in $\mathbb{S}^{k-1}$.

  \emph{Step 2: polygons.} For $x \in (\mathbb{S}^{1})^{m}$, $D_{\Om{m}}(x)$ is the
  single coordinate of the bivector $\mathcal{A}(x) \in
  \Lambda^{2}\mathbb{R}^{2}$. By Lemma~4.2 of \cite{medgyes-maxvol-d4}, the
  triangle inequality and Lemma~\ref{lem:frequencies},
  \begin{equation*}
    |D_{\Om{m}}(x)| = |\mathcal{A}(x)|
      \leq \sum_{1 \leq k < m/2} 2\sin(k\theta)\,|y_{k} \wedge z_{k}|
      \leq \gamma_{m}.
  \end{equation*}
  For $x_{j} = (\cos j\theta, \sin j\theta)$ every term
  $\det(x_{j}, x_{j+1})$ equals $\sin\theta$, so
  $D_{\Om{m}}(x) = m\sin\theta = \gamma_{m}$.

  \emph{Step 3: the polytopes.} Both a regular $k$-simplex and a regular $m$-gon are
  simplicial and contain their centroid, the origin, in their interiors. The
  facets of the regular $k$-simplex omit one vertex each and the edges of the
  regular $m$-gon join consecutive vertices, so they realise $\Sk{k}$ and
  $\Om{m}$.
\end{proof}

\subsection{Several factors in orthogonal subspaces}

We now combine the polytopes of Proposition~\ref{prop:factors}.

\begin{proposition}
  \label{prop:sum}
  Let $\mathbb{R}^{d} = E_{1} \oplus \dots \oplus E_{q}$ be an orthogonal
  decomposition with $d \geq 2$. For each $i$ let $Q_{i} \subset E_{i}$ be one
  of the polytopes of Proposition~\ref{prop:factors}, of dimension
  $\dim E_{i}$, with vertices labelled so that they realise the factor
  $\mathcal{L}_{i}$. Let $n$ be the total number of vertices. Then
  $P = \conv(Q_{1} \cup \dots \cup Q_{q})$ lies in $\mathcal{P}_{d}(n)$, its
  vertices realise $\mathcal{L}_{1} * \dots * \mathcal{L}_{q}$, and
  \begin{equation*}
    d!\,\vol_{d}(P) = \prod_{i=1}^{q}\sigma(\mathcal{L}_{i}).
  \end{equation*}
\end{proposition}

\begin{proof}
  Steps~1 and~2 show that the facets of $P$ are the convex hulls of one facet
  from each $Q_{i}$, and Step~3 computes the volume.

  \emph{Step 1: the number of vertices and facets.} $P$ is the iterated direct
  sum of the polytopes $Q_{i}$ \cite[Section~2.6]{medgyes-maxvol-d4}. By
  \cite[Section~15.1.3]{henk-richter-gebert-ziegler-2017}, the direct sum of
  two polytopes that contain the origin in their interiors has as its
  dimension the sum of their dimensions, as its number of vertices the sum of
  their numbers of vertices, and as its number of facets the product of their
  numbers of facets. We may apply this repeatedly, since each partial direct
  sum again contains the origin in its interior: if two summands contain the
  balls of radius $\rho > 0$ about the origin in their subspaces, then their
  direct sum contains every point $y + y'$ with $|y| + |y'| \leq \rho$, and
  hence a ball about the origin. So $P$ is $d$-dimensional, has $n$ vertices,
  all on $\mathbb{S}^{d-1}$, and its number of facets is the product of the
  numbers of facets of the $Q_{i}$.

  \emph{Step 2: the facets.} Choose a facet $G_{i}$ of each $Q_{i}$. Since the
  origin is in the interior of $Q_{i}$, there is a linear functional
  $\psi_{i}$ on $E_{i}$ such that $\psi_{i} \leq 1$ on $Q_{i}$, with equality
  exactly on $G_{i}$. Let $\psi(x) = \sum_{i}\psi_{i}(\pi_{i}x)$, where
  $\pi_{i}$ is the orthogonal projection onto $E_{i}$. On $Q_{i}$ the
  functional $\psi$ equals $\psi_{i}$, so $\psi \leq 1$ at every vertex of
  $P$, with equality exactly at the vertices of $G_{1}, \ldots, G_{q}$. Hence
  $G = \conv(G_{1} \cup \dots \cup G_{q})$ is a face of $P$
  \cite[Definition~2.1]{ziegler-1995}.

  Each $G_{i}$ is a simplex with $\dim E_{i}$ vertices, which are linearly
  independent since they are affinely independent and lie in
  $\{\psi_{i} = 1\}$. As the subspaces $E_{i}$ are orthogonal, all
  $\sum_{i}\dim E_{i} = d$ vertices of $G$ are linearly independent, so $G$ is
  a $(d-1)$-simplex and thus a facet. The number of facets obtained in this
  way is the product in Step~1, so there are no others, and the vertices of
  $P$ realise $\mathcal{L}_{1} * \dots * \mathcal{L}_{q}$.

  \emph{Step 3: the volume.} By Lemma~\ref{lem:coherent} the orientation of
  the join is coherent, so $d!\,\vol_{d}(P) = |D(p)|$ by
  Lemma~\ref{lem:volume}, where $p$ is the configuration of the vertices of
  $P$. Applying Lemma~\ref{lem:orthjoin} $q - 1$ times gives
  $|D(p)| = \prod_{i=1}^{q}|D_{\mathcal{L}_{i}}(\bar{p}^{(i)})|$, where
  $\bar{p}^{(i)}$ are the coordinates of the vertices of $Q_{i}$ in an
  orthonormal basis of $E_{i}$. By Proposition~\ref{prop:factors} the $i$-th
  factor equals $\sigma(\mathcal{L}_{i})$.
\end{proof}

\subsection{Proof of the main theorem}

The reductions give an upper bound for all configurations of points on the
sphere, convex or not, and Proposition~\ref{prop:sum} shows that it is
attained. We record this as a separate statement, since it is stronger than
the bound for polytopes.

\begin{theorem}
  \label{thm:sigma}
  For $\mathcal{C}$ as in Theorem~\ref{thm:main},
  \begin{equation*}
    \sigma(\mathcal{C}) = \prod_{i=1}^{r} c_{k_{i}}
      \prod_{i=1}^{s}\gamma_{m_{i}}.
  \end{equation*}
\end{theorem}

\begin{proof}
  \emph{Step 1: upper bound.} Let $\mathcal{L}$ be the last factor of
  $\mathcal{C}$. Corollary~\ref{cor:reduction} removes all the other factors,
  and Proposition~\ref{prop:factors} gives $\sigma(\mathcal{L})$. Hence
  $\sigma(\mathcal{C})$ is at most the stated product.

  \emph{Step 2: attainment.} The vertices of the polytope of
  Proposition~\ref{prop:sum} form a configuration
  $p \in (\mathbb{S}^{d-1})^{n}$ for which $|D_{\mathcal{C}}(p)|$ equals the
  product.
\end{proof}

\begin{proof}[Proof of Theorem~\ref{thm:main}]
  Label the vertices of $P$ so that they realise $\mathcal{C}$. The
  orientation of $\mathcal{C}$ is coherent by Lemma~\ref{lem:coherent}, so
  Lemma~\ref{lem:volume} and Theorem~\ref{thm:sigma} give
  \begin{equation*}
    d!\,\vol_{d}(P) \leq \sigma(\mathcal{C})
      = \prod_{i=1}^{r}c_{k_{i}}\prod_{i=1}^{s}\gamma_{m_{i}}.
  \end{equation*}
  Equality holds for the polytope of Proposition~\ref{prop:sum}.
\end{proof}

\subsection{Remarks}

\begin{remark}
  \label{rem:sharp}
  The hypothesis $m_{i} \leq 6$ is essential for Theorem~\ref{thm:sigma}: for
  $m \geq 7$ and $\theta = 2\pi/m$, the unit vectors
  $x_{j} = (\cos 2j\theta, \sin 2j\theta)$ have
  $D_{\Om{m}}(x) = m\sin 2\theta > \gamma_{m}$
  \cite[Remark~4.4]{medgyes-maxvol-d4}, because
  $\theta < 2\theta < \pi - \theta$. These points wind around the origin
  twice and are not the vertices of a convex $m$-gon in this order, so the
  example does not show that Theorem~\ref{thm:main} fails for $m \geq 7$; it
  shows that the unrestricted spherical bound of Theorem~\ref{thm:sigma}
  does.
\end{remark}

\begin{remark}
  \label{rem:filliman}
  For $s = 0$, let $Q$ be a polytope with boundary complex $\mathcal{C}$ that
  is an orthogonal projection of a regular simplex of edge length $\sqrt{2}$.
  Filliman showed that $d!\,\vol_{d}(Q) \leq \prod_{i}(k_{i} + 1)^{1/2}$
  \cite[Section~3]{filliman-1990-extreme}. Every polytope of this type is the
  image of such a $Q$ under an affine map, and for a polytope inscribed in
  $\mathbb{S}^{d-1}$ the inequality of arithmetic and geometric means bounds
  the determinant of this map by $(n/d)^{d/2}$. If $k_{1} = \dots = k_{r}$,
  the product of the two bounds is $\prod_{i}c_{k_{i}}$, which gives
  Theorem~\ref{thm:main} in this case; otherwise it is larger.
\end{remark}

\begin{remark}
  \label{rem:lemma2}
  For $s \leq 1$, Theorem~\ref{thm:main} can also be derived from
  \cite[Lemma~2]{horvath-langi-2016} if one assumes that the largest volume
  within the type is attained by some $P$. That lemma then applies to any two
  vertices $q_{1}, q_{2}$ of one simplex and any vertex $p$ outside it, and
  gives $|q_{1} - p| = |q_{2} - p|$, that is, $q_{1} - q_{2}$ is orthogonal to
  $p$. Hence the edge vectors of different simplices are orthogonal to each
  other and to the vertices of the polygon, which therefore lie in a $2$-plane.
  So $d!\,\vol_{d}(P)$ is the product of the numbers
  $k_{i}!\,\vol_{k_{i}}$ of the simplices and, if $s = 1$, twice the area of
  the polygon, and the bound follows from Lemma~\ref{lem:simplex} and
  Proposition~\ref{prop:factors}. Since $\Om{3} = \Sk{2}$ and
  $\Om{4} = \Sk{1} * \Sk{1}$, this covers all types with at most one pentagon
  or hexagon. The lemma does not apply to two vertices of a pentagon or
  hexagon, and the maximum within a type need not exist a priori, since the
  polytopes of a given type do not form a closed set.
\end{remark}

\section*{AI assistance}

An AI assistant was used during this work, including for mathematical
discussion, drafting and revising the text, and checking the cited statements
against their sources. The proofs do not depend on the assistant: they rest on
the cited results and on the arguments given here.

\section*{Statements and Declarations}

\textbf{Competing interests.} The author has no competing interests to declare.

\textbf{Funding.} No funding was received for this work.

\textbf{Data availability.} No data were generated.

\providecommand{\bibcommenthead}{}
\nocite{sn-settings}
\bibliographystyle{sn-mathphys-num}
\bibliography{references}

@settings{sn-settings,
  key     = {sn-settings},
  options = {nameyear},
}

@article{berman-hanes-1970,
  author  = {Berman, Joel D. and Hanes, Kit},
  title   = {Volumes of polyhedra inscribed in the unit sphere in {$E^3$}},
  journal = {Math. Ann.},
  volume  = {188},
  number  = {1},
  pages   = {78--84},
  year    = {1970},
  doi     = {10.1007/BF01435416},
}

@book{fejes-toth-1964,
  author    = {Fejes T\'{o}th, L\'{a}szl\'{o}},
  title     = {Regular Figures},
  series    = {International Series of Monographs on Pure and Applied
               Mathematics},
  volume    = {48},
  publisher = {Pergamon Press},
  address   = {Oxford},
  year      = {1964},
}

@article{filliman-1990-exterior,
  author  = {Filliman, P.},
  title   = {Exterior algebra and projections of polytopes},
  journal = {Discrete Comput. Geom.},
  volume  = {5},
  number  = {3},
  pages   = {305--322},
  year    = {1990},
  doi     = {10.1007/BF02187792},
}

@article{filliman-1990-extreme,
  author  = {Filliman, P.},
  title   = {The extreme projections of the regular simplex},
  journal = {Trans. Am. Math. Soc.},
  volume  = {317},
  number  = {2},
  pages   = {611--629},
  year    = {1990},
  doi     = {10.1090/S0002-9947-1990-0989573-6},
}

@incollection{henk-richter-gebert-ziegler-2017,
  author    = {Henk, Martin and Richter-Gebert, J\"{u}rgen and Ziegler,
               G\"{u}nter M.},
  title     = {Basic properties of convex polytopes},
  booktitle = {Handbook of Discrete and Computational Geometry},
  edition   = {Third},
  editor    = {Goodman, Jacob E. and O'Rourke, Joseph and T\'{o}th, Csaba D.},
  chapter   = {15},
  pages     = {383--413},
  publisher = {CRC Press},
  address   = {Boca Raton, FL},
  year      = {2017},
  doi       = {10.1201/9781315119601},
}

@article{hoehner-2026,
  author        = {Hoehner, Steven},
  title         = {On maximum volume polytopes inscribed in the sphere},
  year          = {2026},
  eprint        = {2611.10777v1},
  archivePrefix = {arXiv},
  primaryClass  = {math.CO},
  doi           = {10.48550/arXiv.2611.10777},
}

@article{hoehner-ledford-2026,
  author        = {Hoehner, Steven and Ledford, Jeff},
  title         = {The maximum volume polytope with nine vertices inscribed in
                   the sphere},
  year          = {2026},
  eprint        = {2608.04392v2},
  archivePrefix = {arXiv},
  primaryClass  = {math.MG},
  doi           = {10.48550/arXiv.2608.04392},
}

@article{horvath-langi-2016,
  author  = {Horv\'{a}th, \'{A}kos G. and L\'{a}ngi, Zsolt},
  title   = {Maximum volume polytopes inscribed in the unit sphere},
  journal = {Monatsh. Math.},
  volume  = {181},
  number  = {2},
  pages   = {341--354},
  year    = {2016},
  doi     = {10.1007/s00605-016-0949-2},
}

@article{medgyes-maxvol-d4,
  author        = {Medgyes, Csaba},
  title         = {Inscribed $4$-polytopes of maximal volume with seven to ten
                   vertices},
  year          = {2026},
  eprint        = {2610.26886v2},
  archivePrefix = {arXiv},
  primaryClass  = {math.MG},
  doi           = {10.48550/arXiv.2610.26886},
}

@misc{medgyes-maxvol-d5,
  author = {Medgyes, Csaba},
  title  = {Inscribed $5$-polytopes of maximal volume with nine vertices},
  year   = {2026},
}

@article{schoenberg-1950,
  author  = {Schoenberg, I. J.},
  title   = {The finite {F}ourier series and elementary geometry},
  journal = {Am. Math. Mon.},
  volume  = {57},
  number  = {6},
  pages   = {390--404},
  year    = {1950},
  doi     = {10.2307/2307639},
}

@phdthesis{wimmer-1998,
  author = {Wimmer, Lienhard},
  title  = {Das maximale {V}olumen der konvexen {H}\"{u}lle von {P}unkten auf
            der {E}inheitskugel},
  school = {Universit\"{a}t Salzburg},
  year   = {1998},
  url    = {http://lienhard-wimmer.com/source/stud/diss.html},
}

@misc{ye-d5-n9-2026,
  author    = {Ye, Zi-Ning},
  title     = {The maximum volume of a nine-vertex $5$-polytope inscribed in
               the unit sphere},
  publisher = {Zenodo},
  year      = {2026},
  doi       = {10.5281/zenodo.25592642},
}

@book{ziegler-1995,
  author    = {Ziegler, G\"{u}nter M.},
  title     = {Lectures on Polytopes},
  series    = {Graduate Texts in Mathematics},
  volume    = {152},
  publisher = {Springer},
  address   = {New York},
  year      = {1995},
  doi       = {10.1007/978-1-4613-8431-1},
}

\end{document}